\documentclass[12pt]{amsart}

\usepackage{amssymb,amsthm,graphicx,caption,mwe,float,adjustbox, comment, hyperref}%

\makeatletter
\newcommand*\rel@kern[1]{\kern#1\dimexpr\macc@kerna}
\newcommand*\widebar[1]{%
  \begingroup
  \def\mathaccent##1##2{%
    \rel@kern{0.8}%
    \overline{\rel@kern{-0.8}\macc@nucleus\rel@kern{0.2}}%
    \rel@kern{-0.2}%
  }%
  \macc@depth\@ne
  \let\math@bgroup\@empty \let\math@egroup\macc@set@skewchar
  \mathsurround\z@ \frozen@everymath{\mathgroup\macc@group\relax}%
  \macc@set@skewchar\relax
  \let\mathaccentV\macc@nested@a
  \macc@nested@a\relax111{#1}%
  \endgroup
}
\makeatother

\newtheorem{thm}{Theorem}

\newtheorem{cor}{Corollary}

\newtheorem{prop}{Proposition}
\newtheorem{con}{Conjecture}

\title [An answer regarding the sum of inverses of subgroup orders in finite groups]{An answer regarding the sum of inverses of subgroup orders in finite groups}
\author[McCulloch]{Ryan McCulloch}
\address{Department of Mathematics and Statistics, Binghamton University, Binghamton, NY 13902; rmccullo1985@gmail.com}
\date{\today}

\begin{document}
	
\begin{abstract}
In this note we prove the conjecture: ``There is no constant $c > 1$ such that $f(G) > c$, for all finite non-cyclic groups $G$'', where $f(G)$ is the sum of the inverses of the subgroup orders of $G$ over all of its subgroups.  The conjecture was raised by T\u{a}rn\u{a}uceanu and appears in a 2024 paper of his.  

\end{abstract}


\maketitle

Following \cite{suminv}, for a finite group $G$ we let $$f(G) = \sum_{H \leq G} \frac{1}{|H|}.$$  A ZM-group is a finite group with all its Sylow subgroups cyclic. (The ``ZM'' stands for``Zassenhaus metacyclic'', in case you were wondering).  We refer the reader to Chapter IV Theorem 2.11 of the newly translated English version of Huppert \cite{newhup} for the classification of ZM-groups.  The facts we need are that every ZM-group is of type $$\mathrm{ZM}(m, n, r) = \langle a,b \,\, | \,\, a^m = b^n = 1, b^{-1}ab = a^r \rangle,$$
where the triple $(m, n, r)$ satisfies the conditions $$\mathrm{gcd}(m, n) = \mathrm{gcd}(m, r-1) = 1$$ and $$r^n \equiv 1 \bmod m.$$

Note that $r=1$ implies that $m=1$, and in such case $\mathrm{ZM}(m,n,r) = \mathrm{ZM}(1,n,1)$ is cyclic of order $n$.  Since $a^r = a^{r \bmod m}$ in a ZM-group, we obtain $$\mathrm{ZM}(m,n,r) = \mathrm{ZM}(m,n,r \bmod m).$$  So for non-cyclic ZM-groups, we can assume $2 \leq r \leq m-1$, and this implies $m > 2$.

The main result of \cite{suminv} is that if $f(G) \leq 2$, then $G$ is a ZM-group; and for any group $G \cong \mathrm{ZM}(m,n,r)$, a formula is given for $f(G)$ in terms of the type $(m,n,r)$.  Note that some ZM-groups $G$ will have $f(G) > 2$.  We quote the result below.

\begin{thm}\label{thm:ZM}
Let $G$ be a finite group with $f(G) \leq 2$.  Then there exists a triple $(m,n,r)$ such that $G \cong \mathrm{ZM}(m,n,r)$.  Moreover, for any group $G \cong \mathrm{ZM}(m,n,r)$, we have $$f(G) = \frac{1}{mn} \sum_{m_1 | m, n_1 | n} m_1 n_1 \mathrm{gcd}\Big(m_1, \frac{r^n - 1}{r^{n_1}-1}\Big).$$
\end{thm}

When $m$ or $n$ is a prime, the formula for $f(G)$ when $G \cong \mathrm{ZM}(m,n,r)$ is also provided in \cite{suminv} as a corollary to Theorem \ref{thm:ZM}.  For our purposes, we only need the formula when $m$ is a prime, and we provide this below.  Note that $\sigma(n)$ is the sum of all divisors of a positive integer $n$.

\begin{cor}\label{cor:ZM}
Suppose $G$ is a finite group with $G \cong \mathrm{ZM}(m,n,r)$ where $m$ is a prime.  We have $$f(G) = \frac{1}{mn} \Big[ (m^2+1)\sigma(n) - m(m-1) d \sigma\Big(\frac{n}{d}\Big)\Big],$$ where $d$ is the multiplicative order of $r$ modulo $m$.
\end{cor}

We now present the formula when $d$ is a prime and $n=d^t$ for some positive integer $t$.

\begin{cor}\label{cor:ZMt}
Suppose $G$ is a finite group with $G \cong \mathrm{ZM}(m,n,r)$ where $m > 2$ is a prime, $r$ is such that $2 \leq r \leq m-1$ and the multiplicative order of $r$ modulo $m$ is a prime, say $d$, and $n=d^t$ for some positive integer $t$.  We have $$f(G) = \frac{1}{md^t} \Big[ (m^2+1)\Big(\frac{d^{t+1}-1}{d-1}\Big) - m(m-1) d \Big( \frac{d^t-1}{d-1}\Big)\Big].$$
\end{cor}

\begin{proof}
We establish that this choice of $(m,n,r)$ does indeed yield a ZM-group.  The formula $f(G)$ follows directly from Corollary \ref{cor:ZM} and from the formula for $\sigma(d^k)$ when $d$ is a prime.  Note since $r^d \equiv 1 \bmod m$ and $n=d^t$, the condition $r^n \equiv 1 \bmod m$ is satisfied.  We have $\mathrm{gcd}(m,r-1)$ holding since $m$ is a prime and $2 \leq r \leq m-1$.  Finally, as $d$ is the multiplicative order of $r$ modulo $m$, $d$ divides $\phi(m) = m-1$ since $m$ is prime, and so $\mathrm{gcd}(m,d) = 1$ and thus $\mathrm{gcd}(m,d^t) = \mathrm{gcd}(m,n) = 1$.
\end{proof}

\begin{prop}\label{prop:lim}
Suppose $m,d$ are positive integers with $d > 1$.  We have $$\lim_{t\rightarrow \infty} \frac{1}{md^t} \Big[ (m^2+1)\Big(\frac{d^{t+1}-1}{d-1}\Big) - m(m-1) d \Big( \frac{d^t-1}{d-1}\Big)\Big] = \frac{(m+1)d}{m(d-1)}.$$
\end{prop}

\begin{proof}
$$\lim_{t\rightarrow \infty} \frac{1}{md^t} \Big[ (m^2+1)\Big(\frac{d^{t+1}-1}{d-1}\Big) - m(m-1) d \Big( \frac{d^t-1}{d-1}\Big)\Big] =$$
$$\lim_{t\rightarrow \infty} \frac{(m^2+1)(d^{t+1}-1) - (m^2-m)(d^{t+1}-d)}{md^t(d-1)} =$$
$$\lim_{t\rightarrow \infty} \frac{(m+1)d^{t+1} + (m^2-m)d - (m^2 + 1)}{md^t(d-1)} =$$
$$\lim_{t\rightarrow \infty} \frac{(m+1)d + \frac{m^2-m}{d^{t-1}} - \frac{m^2 + 1}{d^t}}{m(d-1)} = \frac{(m+1)d}{m(d-1)}.$$
\end{proof}

We are now in a position to prove the conjecture stated at the end of \cite{suminv}.

\begin{con}
There is no constant $c > 1$ such that $f(G) > c$, for all finite non-cyclic groups $G$.
\end{con}

\begin{proof}
Suppose by way of contradiction there exists a constant $c > 1$ such that $f(G) > c$, for all finite non-cyclic groups $G$.  Note that if $d$ is a prime divisor of $m-1$, $m$ a prime, then there exists $r$ with $2 \leq r \leq m-1$ so that the multiplicative order of $r$ modulo $m$ is $d$; this follows by Cauchy's Theorem applied to the group $\mathbb{Z}_m^{\times}$.  Thus for $d$ a prime divisor of $m-1$, $m >2$ a prime, and $t$ a positive integer, the group $\mathrm{ZM}(m,d^t,r)$ satisfies the hypotheses of Corollary \ref{cor:ZMt}, and Corollary \ref{cor:ZMt} gives a formula for $f(G)$.  

Now, for any prime $d$, since $d$ and $1$ are coprime, by Dirichlet's Theorem, there exists an integer $k$ and a prime $m$ so that $dk + 1 = m$ (in fact Dirichlet's Theorem says there are infinitely many such primes $m$, but we only need one).  In other words, for each prime $d$ there exists a prime $m$ so that $d$ divides $m-1$.  Order the prime numbers $2=d_1 < d_2 < \dots$, and let $m_1 , m_2 , \dots$ be a list of primes where $d_i$ divides $m_i - 1$ for all $i \in \mathbb{Z}_+$.  Of course $\lim_{s \rightarrow \infty} d_i = \infty$, and since $d_i < m_i$ for all $i \in \mathbb{Z}_+$, we obtain $\lim_{s \rightarrow \infty} m_i = \infty$.  Hence $$\lim_{s \rightarrow \infty} \frac{(m_s+1)d_s}{m_s(d_s-1)} = \lim_{s \rightarrow \infty} \frac{\Big( 1 + \frac{1}{m_s} \Big)} {\Big( 1 - \frac{1}{d_s} \Big)} = 1,$$ and one can choose $s$ large enough so that $$1 < \frac{(m_s+1)d_s}{m_s(d_s-1)} < c.$$

By Proposition \ref{prop:lim}, for a group $G = \mathrm{ZM}(m_s,{d_s}^t,r_s)$, where the multiplicative order of $r_s$ modulo $m_s$ is $d_s$, we have $$\lim_{t \rightarrow \infty} f(G) = \frac{(m_s+1)d_s}{m_s(d_s-1)}.$$  Thus we can choose $t$ large enough so that the non-cyclic ZM-group $G = \mathrm{ZM}(m_s,{d_s}^t,r_s)$ has $1 < f(G) < c$, a contradiction.
\end{proof}

\bigskip\noindent{\bf Generative AI.} No use of generative AI was used in the preparation of this paper.

\bigskip\noindent{\bf Funding.} The author did not receive support from any organization for the submitted work. 

\bigskip\noindent{\bf Conflict of interest.} The author declares that he has no conflict of interest. 

\bigskip\noindent{\bf Data availability.} The manuscript has no associated data.

\end{document}